\documentclass[11pt,a4paper]{article}
\usepackage[margin=27mm]{geometry}
\usepackage{lmodern}
\usepackage{amsmath,amssymb,amsthm}
\usepackage[numbers,sort&compress]{natbib}
\usepackage[hidelinks]{hyperref}
\usepackage{color}

\newif\ifreviewchanges
\reviewchangestrue

\let\le\leqslant
\let\ge\geqslant
\numberwithin{equation}{section}

\newtheorem{theorem}{Theorem}[section]
\newtheorem{lemma}[theorem]{Lemma}
\newtheorem{proposition}[theorem]{Proposition}
\newtheorem{corollary}[theorem]{Corollary}

\theoremstyle{definition}
\newtheorem*{conjecture*}{Conjecture}
\newtheorem*{definition*}{Definition}
\newtheorem{example}{Example}
\theoremstyle{remark}
\newtheorem{remark}{Remark}

\title{The Ulam diametric problem for permutations: structure, exact bounds, and stability}
\author{
Yubo Sun\thanks{\raggedright
Institute of Mathematics and Interdisciplinary Sciences,
Xidian University, Xi'an 710126, China.
Email:~\href{mailto:ybsun@cnu.edu.cn}{\texttt{ybsun@cnu.edu.cn}}.
}
\and
Xiaochen Zhao\thanks{\raggedright
Corresponding author.
School of Mathematical Sciences,
Capital Normal University, Beijing 100048, China.
Email:~\href{mailto:2250501013@cnu.edu.cn}{\texttt{2250501013@cnu.edu.cn}}.
}
\and
Gennian Ge\thanks{\raggedright
School of Mathematical Sciences,
Capital Normal University, Beijing 100048, China.
Email:~\href{mailto:gnge@zju.edu.cn}{\texttt{gnge@zju.edu.cn}}.
}
}
\date{}
\hypersetup{pdfauthor={Yubo Sun, Xiaochen Zhao, Gennian Ge},pdftitle={The Ulam diametric problem for permutations: structure, exact bounds, and stability}}

\begin{document}
\maketitle

\begin{abstract}
Devlin and Douhovnikoff conjectured that any anticode of diameter at most $d$ in the Ulam metric on $S_n$ has size at most $(n)_d=n!/(n-d)!$, and that for $d<n-2$, the extremal families are precisely the cylinders with $d$ free symbols. In this paper, we confirm their conjecture whenever $n$ exceeds an explicit threshold of the form $2^{d+O(d^{2/3})}$. More generally, for $1\le d<n$, we show that every anticode of diameter at most $d$ with size exceeding $\Theta_d n^{d-1}$ admits a unique maximal extension of diameter at most $d$, where $\Theta_d$ depends only on $d$. Specifically, this extension is a \emph{lifted Ulam ball}, obtained by inserting $d-2r$ free symbols into a Ulam ball of radius $r$. Building upon this result, we fix $d$ and consider each $0\le k\le\lfloor d/2\rfloor$. For sufficiently large $n$, we determine the maximum size among anticodes not contained in any such lifted ball of radius smaller than $k$. We also reveal an unusual stability phenomenon in the Ulam diametric problem. For fixed $d\ge2$, among lifted Ulam balls with $d-2r$ free symbols and radius $r$, those of radii zero and one both have size $n^d+O_d(n^{d-1})$, yet any two distinct maximal lifted balls intersect in at most $O_d(n^{d-1})$ permutations. Consequently, an anticode of nearly maximum size can be structurally far from every maximum anticode.
\end{abstract}

\section{Introduction}

\subsection{The Ulam diametric problem}
A central theme in extremal combinatorics is the diametric problem, which asks for the maximum cardinality and structure of a family of objects whose pairwise distances in a given metric are bounded by a prescribed value. In this paper, we study the diametric problem for permutations of $n$ symbols under the Ulam metric. Equivalently, we seek the maximum size of a family of permutations of $n$ symbols in which every two members share a common subsequence of length at least $n-d$.

For integers $i$ and $j$, let $[i,j]$ denote the set $\{i,i+1,\ldots,j\}$ if $i\le j$, and the empty set $\varnothing$ otherwise. In particular, we set $[n]\triangleq [1,n]$. For a finite symbol set $T$, let $S_T$ denote the set of all permutations of $T$, and write $S_n\triangleq S_{[n]}$. We view each permutation $\alpha\in S_T$ as a sequence of length $|T|$. Given a subset $W\subseteq T$, the restriction $\alpha|_W$ is the subsequence obtained from $\alpha$ by retaining the symbols in $W$. For $A\subseteq T$, we further write $\alpha-A\triangleq\alpha|_{T\setminus A}$ for the subsequence obtained by deleting the symbols in $A$.

For any $\alpha,\beta\in S_T$, the \emph{Ulam distance} between $\alpha$ and $\beta$ is defined as
\[
 d_U(\alpha,\beta)\triangleq
 \min\{|A| : A\subseteq T,\ \alpha-A=\beta-A\}
 =|T|-\operatorname{LCS}(\alpha,\beta),
\]
where $\operatorname{LCS}(\alpha,\beta)$ denotes the length of a longest common subsequence of $\alpha$ and $\beta$. Equivalently, $d_U(\alpha,\beta)$ is the minimum number of single-symbol translocations required to transform $\alpha$ into $\beta$, where a translocation deletes one symbol and reinserts it elsewhere. For further background on the Ulam metric and longest common subsequences, we refer the reader to~\cite{DH,BZ,Ulam,BDJ,Hirschberg,KiwiLoeblMatousek}.

A nonempty family $\mathcal{F}\subseteq S_n$ is called an \emph{anticode} of diameter at most $d$ if $d_U(\alpha,\beta)\le d$ for all $\alpha,\beta\in\mathcal{F}$. A natural construction of large anticodes arises from fixing a common subsequence of length $n-d$. Specifically, for $C\subseteq[n]$ and $\pi\in S_{[n]\setminus C}$, the \emph{cylinder} defined by $C$ and $\pi$ is the family
\[
 \{\sigma\in S_n : \sigma-C=\pi\}.
\]
The elements of $C$ are called \emph{free symbols}. All members of this cylinder share the common subsequence $\pi$, so its diameter is at most $|C|$. Moreover, each assignment of distinct positions in $[n]$ to the symbols of $C$ determines a unique member. Consequently, the cylinder has size $(n)_{|C|}$, where $(n)_k\triangleq n!/(n-k)!$ denotes the falling factorial for $0\le k\le n$.

\begin{conjecture*}[Devlin and Douhovnikoff~\cite{DD}]
For $0\le d\le n$, the maximum size of an anticode of diameter at most $d$ in $S_n$ is $(n)_d$. Moreover, if $d<n-2$, every maximum anticode is a cylinder with $d$ free symbols.
\end{conjecture*}

In~\cite[Proposition~2]{DD}, Devlin and Douhovnikoff proved the conjectured maximum size for $d\in\{0,1,n-2,n-1,n\}$. For general $d$, they established an upper bound of $2^{d+O(d^{2/3})}(n)_d$ by bounding the intersection of two Ulam balls of radius $d$. In this work, we confirm their conjecture for sufficiently large $n$. More generally, we characterize the structure of large anticodes and establish a hierarchy of exact extremal bounds. These results also reveal a distinctive stability phenomenon in the Ulam metric. Our approach relies on a structural decomposition of this two-ball intersection when the centers are at distance $d$.

\subsection{Main results}

An anticode of diameter at most $d$ is called \emph{maximum} if it has the largest possible size, and \emph{maximal} if every proper superset has diameter greater than $d$. A \emph{maximal extension} of an anticode is a maximal anticode of diameter at most $d$ that contains it.

For $\pi\in S_T$ and an integer $r\ge0$, the \emph{Ulam ball} of radius $r$ centered at $\pi$ is defined as
\[
 B_r(\pi)\triangleq\{\sigma\in S_T : d_U(\sigma,\pi)\le r\}.
\]
Given $C\subseteq[n]$ and $\pi\in S_{[n]\setminus C}$, we define the \emph{lifted Ulam ball} with free symbol set $C$, center $\pi$, and radius $r$ as
\[
 H(C,\pi,r)\triangleq\{\sigma\in S_n : d_U(\sigma-C,\pi)\le r\},
\]
which consists of all permutations obtainable by inserting the symbols of $C$ into permutations in $B_r(\pi)$. For any two members of $H(C,\pi,r)$, deleting $C$ leaves two permutations at distance at most $r$ from $\pi$. Consequently, they agree after deleting $C$ and at most $2r$ further symbols, so $H(C,\pi,r)$ has diameter at most $|C|+2r$. In particular, when $r=0$, the lifted ball reduces to a cylinder.

Our structural theorem shows that every sufficiently large anticode admits a unique maximal extension, and this extension must be a lifted ball. The size threshold involves the finite sum $\Theta_d$ defined in~\eqref{eq:theta}. In Section~\ref{sec:structure}, we show that $4d^2<\Theta_d<H_d$, where
\[
 H_d\triangleq 2^{d-1} \sqrt{d(2d+1)}
 e^{3(4d(d+1))^{1/3}}=2^{d+O(d^{2/3})}.
\]

\begin{theorem}\label{thm:structure}
Let $1\le d<n$. If $\mathcal{F}\subseteq S_n$ is an anticode of diameter at most $d$ with $|\mathcal{F}|>\Theta_d n^{d-1}$, then $\mathcal{F}$ has diameter $d$ and is contained in a lifted ball $H(C,\pi,r)$ with $|C|+2r=d$. Moreover, $H(C,\pi,r)$ is the unique maximal anticode of diameter at most $d$ containing $\mathcal{F}$.
\end{theorem}

As shown in Section~\ref{sec:external}, the sizes of lifted balls $H(C,\pi,r)$ with $|C|+2r=d$ decrease strictly as $r$ increases. Comparing these sizes immediately yields the exact maximum size of an anticode of diameter at most $d$ together with the equality cases.

\begin{theorem}\label{thm:max}
Let $d\ge1$ and $n>\Theta_d+\binom{d}{2}$. If $\mathcal{F}\subseteq S_n$ is an anticode of diameter at most $d$, then $|\mathcal{F}|\le(n)_d$, with equality if and only if $\mathcal{F}$ is a cylinder with $d$ free symbols.
\end{theorem}

For $0\le d\le n$, an anticode of diameter at most $d$ is called \emph{nontrivial} if it is not contained in any cylinder with $d$ free symbols. Equivalently, its members share no common subsequence of length $n-d$. Devlin and Douhovnikoff~\cite[Section~5]{DD} suggested a Hilton--Milner type strengthening of their conjecture. The following result determines the exact maximum size and the extremal families for sufficiently large $n$.

\begin{theorem}\label{thm:nontriv}
Let $d\ge2$ and $n>\Theta_d+\binom{d}{2}+1$. If $\mathcal{F}\subseteq S_n$ is a nontrivial anticode of diameter at most $d$, then
\[
 |\mathcal{F}|\le(n)_{d-2}\bigl((n-d+1)^2+1\bigr),
\]
with equality if and only if $\mathcal{F}=H(C,\pi,1)$ for some $C\subseteq[n]$ with $|C|=d-2$ and $\pi\in S_{[n]\setminus C}$.
\end{theorem}

\begin{remark}
When $d=2$ and $n>\Theta_2+2=858$, the maximum nontrivial anticodes of diameter at most $2$ are precisely the Ulam balls of radius one, each of which has size $(n-1)^2+1$ by Kong's formula~\cite[Proposition~III.2]{Kong}.
\end{remark}

Under the assumptions of Theorem~\ref{thm:nontriv}, the maximum nontrivial size is smaller than $(n)_d$ by $(n)_{d-2}(n-d)$. For fixed $d$, this gap is of order $n^{d-1}$.

More generally, by successively excluding the largest types of lifted balls, we obtain a hierarchy of exact bounds. Throughout the paper, we write $b_r(m)$ for the size of a Ulam ball of radius $r$ in $S_m$.

\begin{theorem}\label{thm:hierarchy}
Let $2\le k\le\lfloor d/2\rfloor$ and $n\ge k!\Theta_d+\binom{d}{2}$. If $\mathcal{F}\subseteq S_n$ is an anticode of diameter at most $d$ not contained in any lifted ball $H(C,\pi,r)$ with $|C|+2r=d$ and $r<k$, then
\[
 |\mathcal{F}|\le(n)_{d-2k}b_k(n-d+2k),
\]
with equality if and only if $\mathcal{F}=H(C,\pi,k)$ for some $C\subseteq[n]$ with $|C|=d-2k$ and $\pi\in S_{[n]\setminus C}$.

Moreover, every anticode of diameter at most $d$ with size greater than $(n)_{d-2k}b_k(n-d+2k)$ admits a unique maximal extension of diameter at most $d$. This extension is a lifted ball $H(C,\pi,r)$ with $r<k$ and $|C|+2r=d$.
\end{theorem}

The Ulam diametric problem exhibits a departure from the usual stability phenomenon in extremal combinatorics: an anticode of nearly maximum size need not be structurally close to any maximum anticode. Indeed, for fixed $d$ and $|C|+2r=d$, the size of $H(C,\pi,r)$ is $n^d/r!+O_d(n^{d-1})$. Thus, for $d\ge2$, lifted balls of radii zero and one have the same leading asymptotic size, whereas any two distinct maximal lifted balls with $|C|+2r=d$ intersect in at most $O_d(n^{d-1})$ permutations by Corollary~\ref{cor:maximal}\textup{(iii)}. The following corollary makes this phenomenon precise and describes the structure of near-maximum anticodes.

\begin{corollary}\label{cor:stability}
For fixed $d\ge2$, the following statements hold.
\begin{enumerate}
\item[\textup{(i)}]
For all sufficiently large $n$, there exists an anticode $\mathcal{F}\subseteq S_n$ of diameter at most $d$ with $|\mathcal{F}|=(1-o(1))(n)_d$ such that
$|\mathcal{F}\cap\mathcal{G}|=O(n^{d-1})$ for every maximum anticode $\mathcal{G}$ of diameter at most $d$.

\item[\textup{(ii)}]
For any $\varepsilon>0$ and sufficiently large $n$, every anticode $\mathcal{F}\subseteq S_n$ of diameter at most $d$ with $|\mathcal{F}|>(1/2+\varepsilon)(n)_d$ admits a unique maximal extension $H$ of diameter at most $d$. This extension is either a cylinder with $d$ free symbols or a lifted ball of radius one with $d-2$ free symbols. For $d\ge4$, the constant $1/2$ is best possible.
\end{enumerate}
\end{corollary}

\subsection{Proof outline}

We now outline the proof of our structural theorem. Suppose that $\alpha$ and $\beta$ are at Ulam distance $d$ and belong to an anticode $\mathcal{F}$ of diameter at most $d$. Then $\mathcal{F}$ lies in $B_d(\alpha)\cap B_d(\beta)$. In Proposition~\ref{prop:two-balls}, we cover $B_d(\alpha)\cap B_d(\beta)$ by $O_d(1)$ lifted balls together with a set of at most $O_d(n^{d-1})$ exceptional permutations.

To construct this cover, we partition the ground set into classes on which $\alpha$ and $\beta$ induce opposite orders. This partition yields a bounded family of candidate sets such that every deletion set aligning $\alpha$ and $\beta$ contains at least one candidate set. For any permutation in $B_d(\alpha)\cap B_d(\beta)$, we examine its associated candidate set and the deleted symbols outside it. This allows us either to place the permutation in a lifted ball containing $\alpha$ and $\beta$, or to restrict it to the small exceptional set.

Meanwhile, for any lifted ball $H$ in the cover and any external permutation $\rho\notin H$, Lemma~\ref{lem:external} gives $|H\cap B_d(\rho)|=O_d(n^{d-1})$. If $\mathcal{F}$ contains a member outside $H$, this estimate bounds the number of members of $\mathcal{F}$ inside $H$. Summing over the cover forces any sufficiently large anticode to lie entirely within a single lifted ball. Applying the same external bound again rules out any proper extension outside that ball.

The same opposite-order partition also yields a sharp bound on deletion-ball intersections. For a sequence $x$, let $D_t(x)$ denote the set of distinct subsequences obtained by deleting $t$ symbols. For length-$n$ words $x$ and $y$ with $D_{s-1}(x)\cap D_{s-1}(y)=\varnothing$, Sun and Ge~\cite[Theorem~1.1]{SG2} recently proved that
\[
 |D_t(x)\cap D_t(y)|\le\binom{2s}{s}\binom{n-s}{t-s},
 \qquad 1\le s\le t<n.
\]
For permutations, the condition $D_{s-1}(x)\cap D_{s-1}(y)=\varnothing$ is equivalent to $d_U(x,y)\ge s$. In this setting, Proposition~\ref{prop:exact-del} determines the exact maximum and characterizes all equality cases. The numerical upper bound also follows from Zykov's theorem~\cite{Zykov}, because common subsequences correspond to cliques in the graph joining symbol pairs that keep the same relative order. For $1\le s\le t\le n-2$, this exact intersection bound determines how many distinct $t$-deletion traces suffice for unique reconstruction in every permutation code of minimum Ulam distance at least $s$. This connects our result with the work of Wang, Chee, and Vu~\cite{WCV} and with the broader study of sequence reconstruction~\cite{Levenshtein01,GY,PGK,SG1}.

\subsection{Related work}

Diametric and intersection problems have been extensively studied in extremal combinatorics. In the Hamming metric, the diametric theorem was proved by Kleitman~\cite{Kleitman} for the binary cube and by Ahlswede and Khachatrian~\cite{AK} for general alphabets. Subsequently, Frankl~\cite{FranklStability} established a sharp stability theorem for binary anticodes of fixed diameter.

Turning to permutations under the Hamming metric, Frankl and Deza~\cite{DF} determined the maximum size for fixed Hamming diameter and sufficiently large $n$. More generally, a permutation family of Hamming diameter at most $n-t$ is \emph{$t$-intersecting}, meaning that every two members agree in at least $t$ positions. The canonical examples are \emph{$t$-cosets}, which fix the images at $t$ positions. Cameron and Ku~\cite{CK} and Larose and Malvenuto~\cite{LM} characterized the maximum $1$-intersecting families as $1$-cosets. Building upon algebraic methods, Ellis, Friedgut, and Pilpel~\cite{EFP} proved the bound $(n-t)!$ for fixed $t$ and sufficiently large $n$. Ellis~\cite{Ellis} further determined the exact maximum size of a $t$-intersecting family not contained in any $t$-coset for fixed $t$ and sufficiently large $n$. Later, for fixed $t$ and sufficiently large $n$, Ellis and Lifshitz~\cite{EL} obtained the $(n-t)!$ bound when agreement in exactly $t-1$ positions is forbidden. Keller, Lifshitz, Minzer, and Sheinfeld~\cite{KLMS} proved the $(n-t)!$ bound and a stability result in the linear regime $n\ge c_0t$. Chase, Dafni, Filmus, and Lindzey~\cite{CDFL} characterized the maximum $2$-intersecting families for all $n$. Most recently, Keller, Kupavskii, Lifshitz, and Sheinfeld~\cite{KKLS} determined the maximum size for sufficiently large $n$ uniformly in $t$.

In addition, the Ulam metric plays an important role in codes correcting deletions or translocations~\cite{FSM,Kong,Levenshtein92}. Related diametric questions have also been studied under other edit metrics. For binary words under the fixed-length Levenshtein metric, Bar-Lev, Etzion, and Yaakobi~\cite{BEY} determined the minimum and maximum sizes of maximal anticodes of diameter one.

\subsection{Organization}
The rest of this paper is organized as follows. Section~\ref{sec:deletion} introduces opposite-order partitions and studies deletion-ball intersections. Section~\ref{sec:external} analyzes the sizes of lifted balls and bounds their intersections with Ulam balls centered outside them. Section~\ref{sec:structure} decomposes the intersection of two Ulam balls and proves Theorem~\ref{thm:structure}. Section~\ref{sec:extremal} derives Theorems~\ref{thm:max}, \ref{thm:nontriv}, and~\ref{thm:hierarchy}, as well as Corollary~\ref{cor:stability}. Finally, Section~\ref{sec:remarks} concludes the paper with further remarks and open problems.

\section{Opposite-order partitions and deletion intersections}\label{sec:deletion}

To analyze the common subsequences of two permutations $\alpha,\beta\in S_T$, we partition $T$ into classes on each of which $\alpha$ and $\beta$ induce opposite orders.

\begin{definition*}
Let $\alpha,\beta\in S_T$ and $W\subseteq T$. We say that $\alpha$ and $\beta$ have \emph{opposite orders} on $W$ if $\alpha|_W=(w_1,\ldots,w_m)$ implies $\beta|_W=(w_m,\ldots,w_1)$. Equivalently, for any distinct $x,y\in W$, the symbol $x$ precedes $y$ in $\alpha$ if and only if $y$ precedes $x$ in $\beta$.
\end{definition*}

For example, the restrictions $\alpha|_{\{1,2,5\}}=(2,5,1)$ and $\beta|_{\{1,2,5\}}=(1,5,2)$ have opposite orders on $\{1,2,5\}$. Clearly, if $\alpha$ and $\beta$ have opposite orders on a subset of $T$, then any common subsequence contains at most one symbol from that subset.

\begin{lemma}\label{lem:decreasing}
For any $\alpha,\beta\in S_T$, let $\ell\triangleq\operatorname{LCS}(\alpha,\beta)$. Then $T$ can be partitioned into $\ell$ nonempty subsets on each of which $\alpha$ and $\beta$ have opposite orders.
\end{lemma}

\begin{proof}
By relabeling each symbol according to its position in $\alpha$, we may assume without loss of generality that $T=[m]$ and $\alpha=(1,\ldots,m)$. Then the common subsequences of $\alpha$ and $\beta$ are precisely the increasing subsequences of $\beta$. In particular, $\ell$ is the maximum length of an increasing subsequence of $\beta$.

For each $x\in[m]$, let $f(x)$ denote the maximum length of an increasing subsequence of $\beta$ ending at $x$. Along a longest increasing subsequence $(x_1,\ldots,x_\ell)$ of $\beta$, we have $f(x_i)=i$ for every $i\in[1,\ell]$. Indeed, a longer increasing subsequence ending at $x_i$ could be extended by $(x_{i+1},\ldots,x_\ell)$ to yield an increasing subsequence longer than $\ell$. Consequently, each set
\[
 W_i\triangleq\{x\in[m]:f(x)=i\}, \qquad i\in[1,\ell],
\]
is nonempty. If two symbols in $W_i$ appeared in increasing order in $\beta$, an increasing subsequence of length $i$ ending at the first symbol could be extended to the second. Hence the symbols of $W_i$ appear in decreasing order in $\beta$ and in increasing order in $\alpha$. The sets $W_1,\ldots,W_\ell$ form a partition of $[m]$, and restoring the original labels yields the desired partition of $T$.
\end{proof}

For a polynomial $f(z)$, we write $[z^k]f(z)$ for the coefficient of $z^k$ in $f(z)$. Building upon Lemma~\ref{lem:decreasing}, we derive the exact upper bound on the intersection of two deletion balls and characterize all extremal pairs.

\begin{proposition}\label{prop:exact-del}
For integers $1\le s<n$ and $s\le t\le n$, write $n=q(n-s)+r$ with $0\le r<n-s$. Then
\[
 \max_{\substack{\alpha,\beta\in S_n\\ d_U(\alpha,\beta)\ge s}}
 |D_t(\alpha)\cap D_t(\beta)|
 =
 [z^{n-t}](1+qz)^{n-s-r}(1+(q+1)z)^r.
\]
When $n-t\ge2$, a pair $(\alpha,\beta)$ attains the maximum if and only if $\beta$ is obtained by partitioning $\alpha$ into consecutive blocks and reversing each block. Here the partition consists of $n-s-r$ blocks of size $q$ and $r$ blocks of size $q+1$. When $t=n-1$ or $t=n$, every admissible pair attains the maximum, which equals $n$ or $1$, respectively.
\end{proposition}

\begin{proof}
We first consider the boundary cases. When $t=n-1$, the common subsequences are the $n$ one-symbol sequences. When $t=n$, the empty sequence is the unique common subsequence. Both counts match the linear and constant coefficients of the stated polynomial, respectively.

Now assume that $k\triangleq n-t\ge2$, and fix $\alpha,\beta\in S_n$ with $d_U(\alpha,\beta)\ge s$. By Lemma~\ref{lem:decreasing}, we can partition $[n]$ into at most $n-s$ classes on each of which $\alpha$ and $\beta$ have opposite orders. We add empty classes if necessary and denote the resulting $n-s$ class sizes by $m_1,\ldots,m_{n-s}$. Any common subsequence selects at most one symbol from each class. Moreover, the selected symbols uniquely determine the subsequence because they must appear in the order induced by $\alpha$. Hence
\begin{equation}\label{eq:deletion-class-count}
 |D_t(\alpha)\cap D_t(\beta)|
 \le [z^k]\prod_{i=1}^{n-s}(1+m_i z).
\end{equation}
We maximize the right-hand side of~\eqref{eq:deletion-class-count} over nonnegative integer sizes summing to $n$. Since $q\ge1$ and $k\le n-s$, balanced sizes yield a positive coefficient of $z^k$. Thus any maximizing tuple has at least $k$ positive entries. If two entries $u$ and $v$ satisfy $u\ge v+2$, replacing them with $u-1$ and $v+1$ changes the product of their two factors by
\[
 (1+(u-1)z)(1+(v+1)z)-(1+uz)(1+vz)=(u-v-1)z^2.
\]
Since at least $k-2$ of the remaining entries are positive, this replacement strictly increases the coefficient of $z^k$. Therefore, the maximizing sizes differ by at most one. Since they sum to $n=q(n-s)+r$, there are $n-s-r$ sizes equal to $q$ and $r$ sizes equal to $q+1$.

To show that this bound is attained, partition $\alpha$ into consecutive blocks of these sizes and reverse each block to form $\beta$. Every common subsequence selects at most one symbol from each block. Conversely, every such selection yields a common subsequence by reading the chosen symbols in block order. Since the blocks are disjoint, distinct selections produce distinct subsequences. In particular, the longest common subsequences have length $n-s$, so $d_U(\alpha,\beta)=s$. Counting all selections of $k$ symbols gives the stated coefficient.

Conversely, suppose that $(\alpha,\beta)$ attains the maximum. Equality in the coefficient bound forces the class sizes to be balanced and therefore strictly positive. Moreover, equality in~\eqref{eq:deletion-class-count} implies that every choice of $k$ symbols from distinct classes gives a common subsequence. Since $2\le k\le n-s$, any two symbols from different classes can be extended to such a $k$-element selection. Consequently, these two symbols appear in the same relative order in both permutations. If a symbol from another class lies between two symbols of the same class in $\alpha$, then preserving its relative order with both symbols would also preserve the relative order of those two symbols in $\beta$. This contradicts the fact that $\alpha$ and $\beta$ have opposite orders within each class. Therefore, the classes form consecutive blocks in $\alpha$. These blocks occur in the same order in both permutations, and each block is reversed in $\beta$. This completes the proof.
\end{proof}

\begin{remark}
When $n>2s$, we have $q=1$ and $r=s$. When $n=2s$, we have $q=2$ and $r=0$. In both cases, the polynomial in Proposition~\ref{prop:exact-del} simplifies to $(1+2z)^s(1+z)^{n-2s}$. For $t=s$, the maximum is $2^s$ and is attained by $s$ disjoint adjacent transpositions.

Wang, Chee, and Vu~\cite{WCV} studied permutation reconstruction from distinct deletion traces. Consider the class of all permutation codes of minimum Ulam distance at least $s$, where $1\le s\le t\le n-2$. Proposition~\ref{prop:exact-del} determines the minimum number of distinct traces from $t$ arbitrary deletions that suffices for unique reconstruction uniformly over this class. Specifically, a set of traces is confusable if and only if it lies in the intersection of the deletion balls of two distinct codewords. Thus the required number of traces is one more than the maximum in Proposition~\ref{prop:exact-del}. Moreover, any extremal pair forms a two-codeword code showing that this number is sharp. For $s=t=2$, the required number is five, recovering the result of Wang, Chee, and Vu for single-deletion-correcting permutation codes.
\end{remark}

Whenever $d_U(\alpha,\beta)>r$, the opposite-order partition also yields a small witness subset on which the Ulam distance already exceeds $r$.

\begin{lemma}\label{lem:witness}
Let $\alpha,\beta\in S_T$ and let $r\ge0$ be an integer. If $d_U(\alpha,\beta)>r$, then there exist pairwise disjoint subsets $W_1,\ldots,W_k$ of $T$ on each of which $\alpha$ and $\beta$ have opposite orders, satisfying
\[
 |W_i|\ge 2 \quad \text{for } i\in[1,k], \qquad
 \sum_{i=1}^k (|W_i|-1)=r+1.
\]
Consequently, $W\triangleq\bigcup_{i=1}^k W_i$ satisfies $|W|\le 2r+2$ and $d_U(\alpha|_W,\beta|_W)>r$.
\end{lemma}

\begin{proof}
By Lemma~\ref{lem:decreasing}, we partition $T$ into $\ell=\operatorname{LCS}(\alpha,\beta)$ classes on each of which $\alpha$ and $\beta$ have opposite orders. We designate one representative in each class. Since
\[
 |T|-\ell=d_U(\alpha,\beta)\ge r+1,
\]
we can select $r+1$ symbols outside these representatives. For each class containing at least one selected symbol, we form $W_i$ from its selected symbols together with its representative. Then $|W_i|\ge2$, the two permutations have opposite orders on $W_i$, and
\[
 \sum_{i=1}^k (|W_i|-1)=r+1.
\]
At most $r+1$ classes contain a selected symbol, so $k\le r+1$ and $|W|\le2r+2$. Any common subsequence of $\alpha|_W$ and $\beta|_W$ contains at most one symbol from each $W_i$. It therefore omits at least $\sum_{i=1}^k (|W_i|-1)=r+1$ symbols, which implies $d_U(\alpha|_W,\beta|_W)>r$.
\end{proof}

Next, we use the opposite-order partition to construct a bounded family of $s$-element subsets such that every deletion set aligning the two permutations contains at least one member of this family.

\begin{lemma}\label{lem:candidates}
Let $\alpha,\beta\in S_n$ be such that $d_U(\alpha,\beta)=s$. Then there exists a family of at most $2^s$ subsets of $[n]$ of size $s$, called \emph{candidate sets}, such that every $U\subseteq[n]$ with $\alpha-U=\beta-U$ contains at least one candidate set. Moreover, for each candidate set $S$ with $\alpha-S\ne\beta-S$, there exist distinct symbols $x,y\in[n]\setminus S$ such that every $U$ with $S\subseteq U\subseteq[n]$ and $\alpha-U=\beta-U$ contains at least one of $x$ and $y$.
\end{lemma}

\begin{proof}
By Lemma~\ref{lem:decreasing}, fix a partition of $[n]$ into $n-s$ classes on each of which $\alpha$ and $\beta$ have opposite orders. For each choice of one symbol from every class, we take the complement of the chosen symbols as a candidate set. Clearly, each candidate set has size $s$. If the class sizes are $m_1,\ldots,m_{n-s}$, then the number of candidate sets is
\[
 \prod_{i=1}^{n-s} m_i
 \le 2^{\sum_{i=1}^{n-s}(m_i-1)}
 =2^s,
\]
where $m_i\le2^{m_i-1}$ follows from the binomial theorem.

Now let $U\subseteq[n]$ satisfy $\alpha-U=\beta-U$. Since $\alpha$ and $\beta$ have opposite orders within each class, at most one symbol per class survives after deleting $U$. We select the surviving symbol in each class that meets $[n]\setminus U$ and an arbitrary symbol from each remaining class. The selected symbols contain $[n]\setminus U$, so their complement is a candidate set contained in $U$.

Finally, suppose that a candidate set $S$ satisfies $\alpha-S\ne\beta-S$. Then $\alpha-S$ and $\beta-S$ have opposite orders on some pair of distinct symbols $x,y\in[n]\setminus S$. If both symbols survive after deleting $U$, their relative orders still differ in $\alpha-U$ and $\beta-U$. Therefore, every $U\supseteq S$ with $\alpha-U=\beta-U$ contains at least one of $x$ and $y$.
\end{proof}

For $s\le t\le n$, each sequence in $D_t(\alpha)\cap D_t(\beta)$ corresponds to a $t$-element deletion set containing at least one candidate set from Lemma~\ref{lem:candidates}. This immediately yields the bound
\[
 |D_t(\alpha)\cap D_t(\beta)|\le 2^s\binom{n-s}{t-s}
\]
proved by Devlin and Douhovnikoff~\cite[Lemma~2]{DD}. The following corollary refines this bound in terms of the number of longest common subsequences.

\begin{corollary}\label{cor:bonferroni}
Let $\alpha,\beta\in S_n$ be such that $d_U(\alpha,\beta)=s<t\le n$, and set $M\triangleq |D_s(\alpha)\cap D_s(\beta)|$. Then
\[
 \begin{gathered}
  M\binom{n-s}{t-s}-\binom{M}{2}\binom{n-s-1}{t-s-1}
  \le |D_t(\alpha)\cap D_t(\beta)|
  \le M\binom{n-s}{t-s}+2(2^s-M)\binom{n-s-1}{t-s-1}.
 \end{gathered}
\]
\end{corollary}

\begin{proof}
Every common subsequence of length $n-t$ corresponds to a unique deletion set $U\subseteq[n]$ of size $t$ with $\alpha-U=\beta-U$. By Lemma~\ref{lem:candidates}, each such $U$ contains a candidate set. In particular, the $M$ deletion sets of size $s$ that make the two permutations agree are themselves candidate sets.

Each of these $M$ candidate sets extends to exactly $\binom{n-s}{t-s}$ such $t$-sets. Moreover, any two distinct sets among these $M$ candidates have union of size at least $s+1$, so at most $\binom{n-s-1}{t-s-1}$ extensions contain both. The lower bound then follows from Bonferroni's inequality.

On the other hand, for each remaining candidate set $S$, Lemma~\ref{lem:candidates} gives two fixed symbols outside $S$ such that any extension $U\supseteq S$ with $\alpha-U=\beta-U$ must contain at least one of them. Consequently, each such $S$ contributes at most $2\binom{n-s-1}{t-s-1}$ extensions of size $t$. Since at most $2^s-M$ candidate sets remain, summing over all candidate sets gives the upper bound.
\end{proof}

Since $M\le2^s$, Corollary~\ref{cor:bonferroni} implies that for fixed $s<t$,
\[
 |D_t(\alpha)\cap D_t(\beta)|
 = M\binom{n-s}{t-s}+O_{s,t}(n^{t-s-1})
\]
as $n\to\infty$.

\section{Sizes and external intersections of lifted balls}\label{sec:external}

Throughout this section, let $1\le d<n$. For $0\le r\le\lfloor d/2\rfloor$, let $V_r$ denote the size of a lifted ball $H(C,\pi,r)$ with $|C|+2r=d$. Since relabeling the symbols preserves the Ulam distance, we have $|B_r(\pi)|=b_r(n-|C|)$. Moreover, each member of $H(C,\pi,r)$ is uniquely obtained from a permutation in $B_r(\pi)$ by inserting the symbols of $C$ in one of $(n)_{|C|}$ ways. Consequently,
\[
 V_r=(n)_{d-2r}b_r(n-d+2r).
\]

More generally, an insertion of $k$ new symbols into a sequence of length $N-k$ is specified by assigning the $k$ new symbols to distinct positions in $[N]$ and placing the original sequence, in order, into the remaining positions. Clearly, there are $(N)_k$ such insertions in total, and for $k\ge1$, there are $(N-1)_{k-1}$ insertions once the position of a given new symbol is fixed. For any sequence $L$, we refer to each of its $|L|+1$ insertion slots as a \emph{gap} of $L$.

We first bound the position shift of a surviving symbol between two aligned permutations.

\begin{lemma}\label{lem:position-shift}
Let $\sigma,\tau\in S_T$ and suppose that $\sigma-A=\tau-A$ for some $A\subseteq T$. Then for each $x\in T\setminus A$, the positions of $x$ in $\sigma$ and $\tau$ differ by at most $|A|$.
\end{lemma}

\begin{proof}
In either permutation, the position of $x$ equals its position in the common subsequence $\sigma-A=\tau-A$ plus the number of symbols of $A$ preceding $x$. Since both counts lie in $[0,|A|]$, the two positions differ by at most $|A|$.
\end{proof}

The exact sizes of Ulam balls of radii one and two are given by Kong's formulas.

\begin{lemma}[Propositions~III.2 and~III.3~\cite{Kong}]\label{lem:kong}
For every $m\ge1$, we have $b_1(m)=1+(m-1)^2$.
Moreover, for $m\ge4$,
\[
 b_2(m)=\frac{(m)_4}{2}+m^2-2m+3.
\]
\end{lemma}

\begin{corollary}\label{cor:first-volumes}
We have $V_0=(n)_d$. Moreover, if $d\ge2$, then
\begin{equation}\label{eq:first-gap}
 V_1=(n)_{d-2}\bigl((n-d+1)^2+1\bigr),\qquad
 V_0-V_1=(n)_{d-2}(n-d).
\end{equation}
If $d\ge4$, then
\begin{equation}\label{eq:second-radius}
 V_2=\frac{(n)_d}{2}
 +(n)_{d-4}\bigl((n-d+3)^2+2\bigr).
\end{equation}
\end{corollary}

\begin{proof}
The identity $V_0=(n)_d$ follows from $b_0(n-d)=1$.
For $d\ge2$, substituting the formula for $b_1(n-d+2)$
from Lemma~\ref{lem:kong} into
$V_1=(n)_{d-2}b_1(n-d+2)$ yields the expression for $V_1$,
and taking the difference gives the second identity
in~\eqref{eq:first-gap}. For $d\ge4$, set $m=n-d+4$. By Lemma~\ref{lem:kong},
\[
 V_2=(n)_{d-4}b_2(m)
 =\frac{(n)_{d-4}(m)_4}{2}
 +(n)_{d-4}(m^2-2m+3).
\]
Since $(n)_{d-4}(m)_4=(n)_d$ and
$m^2-2m+3=(n-d+3)^2+2$,
we obtain~\eqref{eq:second-radius}.
\end{proof}

For general radii $r\ge1$, we have the following two-sided estimates on $b_r(m)$.

\begin{lemma}\label{lem:b-bounds}
Let $m\ge r\ge1$. Then
\[
 \frac{(m)_r^2}{r!}\left(1-\frac{r(2r+1)}{m}\right)
 \le b_r(m)\le \frac{(m)_r^2}{r!}.
\]
Moreover, for fixed $r\ge1$, we have $b_r(m)=m^{2r}/r!+O_r(m^{2r-1})$ as $m\to\infty$.
\end{lemma}

\begin{proof}
Fix $\pi\in S_m$. Every $\sigma\in B_r(\pi)$ can be obtained by choosing a subset $E\subseteq[m]$ of size $r$ and inserting its symbols into $\pi-E$. The number of choices is $\binom{m}{r}(m)_r=(m)_r^2/r!$, which yields the upper bound.

For the lower bound, we count insertions that place every symbol of $E$ more than $r$ positions away from its position in $\pi$. For each $x\in E$, at most $2r+1$ positions lie within distance $r$ of its position in $\pi$. Fixing such a position for $x$ allows $(m-1)_{r-1}$ insertions. Hence, for a fixed $E$, at least
\[
 (m)_r-r(2r+1)(m-1)_{r-1}
 =(m)_r\left(1-\frac{r(2r+1)}{m}\right)
\]
insertions satisfy this condition. By Lemma~\ref{lem:position-shift}, any deletion set of size at most $r$ aligning the resulting permutation with $\pi$ must contain all of $E$. Consequently, the resulting permutation uniquely determines $E$ and the insertion positions. Summing over all $E$ yields the lower bound.

Finally, for fixed $r$, the upper and lower bounds differ by $O_r((m)_r^2/m)=O_r(m^{2r-1})$. Since $(m)_r^2/r!=m^{2r}/r!+O_r(m^{2r-1})$, the asymptotic formula follows.
\end{proof}

\begin{proposition}\label{lem:volumes}
Let $1\le d<n$. Then the following statements hold.
\begin{enumerate}
\item[\textup{(i)}]
$V_0>V_1>\cdots>V_{\lfloor d/2\rfloor}$.

\item[\textup{(ii)}]
For $2\le r\le\lfloor d/2\rfloor$, we have
$r!V_r>(n)_d$.

\item[\textup{(iii)}]
If $n\ge4d^2$, then for
$1\le r\le\lfloor d/2\rfloor$,
\begin{equation}\label{eq:volumes}
 \frac{3}{4r!}(n)_d\le V_r
 \le\frac{e^{1/15}}{r!}(n)_d.
\end{equation}

\item[\textup{(iv)}]
For fixed $d$ and $0\le r\le\lfloor d/2\rfloor$,
we have $V_r=n^d/r!+O_d(n^{d-1})$ as $n\to\infty$.
\end{enumerate}
\end{proposition}

\begin{proof}
Throughout the proof, set $g=n-d$ and $m=g+2r$.
Then
\[
 \frac{V_r}{(n)_d}=\frac{b_r(m)}{(m)_{2r}}.
\]

\textup{(i)}
Let $X_j$ denote the length of a longest increasing
subsequence of a uniformly random permutation in $S_j$.
Then
\[
 \frac{V_r}{(n)_d}
 =g!\Pr(X_{g+2r}\ge g+r).
\]
By~\eqref{eq:first-gap}, we have $V_0>V_1$ whenever
$d\ge2$. Fix $1\le r<\lfloor d/2\rfloor$, and set
$L=g+r$ and $N=g+2r+1$.

Let $\sigma$ be a uniformly random permutation in $S_N$.
Deleting a uniformly random entry yields a uniform permutation in $S_{N-1}$,
while inserting an entry with independently and uniformly chosen position
and value ranks yields a uniform permutation in $S_{N+1}$. We compare the probabilities
that the resulting permutations have increasing
subsequences of length at least $L$ and $L+1$,
respectively. Conditioned on $\sigma$, these
probabilities coincide unless the longest increasing
subsequences of $\sigma$ have length exactly $L$.

Suppose that this length equals $L$. Let $c$ be the
number of entries common to all longest increasing
subsequences of $\sigma$, and set $k=N-c$.
Deletion preserves length $L$ with probability $k/N$. For an insertion to increase the length, the new entry
must be in increasing order with all $c$ common entries.
These entries partition each axis into $c+1$ intervals.
Let $a_i$ and $b_i$ denote the numbers of remaining
entries whose positions and values, respectively,
lie in the $i$-th interval. Since
$\sum_i a_i=\sum_i b_i=k$, the probability that
insertion increases the length is at most
\[
 \frac{\sum_i(a_i+1)(b_i+1)}{(N+1)^2}
 \le \frac{(k+1)^2+c}{(N+1)^2}
 \le \frac{k}{N}.
\]
The last inequality follows from
\[
 k(N+1)^2-N((k+1)^2+c)
 =c(N(k-1)-1)\ge0,
\]
where $k\ge N-L=r+1\ge2$.
Moreover, the inequality is strict whenever $c>0$.
Since the permutation
$(1,\ldots,L-1,N,N-1,\ldots,L)$
has longest increasing subsequences of length $L$
with $c=L-1>0$, strict inequality holds with positive
probability. Consequently,
$\Pr(X_{N-1}\ge L)>\Pr(X_{N+1}\ge L+1)$,
which gives $V_r>V_{r+1}$.

\smallskip
\textup{(ii)}
For $r=2$, the inequality follows from
\eqref{eq:second-radius}. Assume that $r\ge3$,
and set $\ell=m-r$. For a partition $\mu$ of $r$,
let $f^\mu$ denote the number of standard Young
tableaux of shape $\mu$. By the Robinson--Schensted
correspondence~\cite{Schensted}, we have
\[
 b_r(m)\ge\sum_{\mu\vdash r}(f^{(\ell,\mu)})^2.
\]

To construct a tableau of shape $(\ell,\mu)$,
choose $r$ labels for the rows below the first row,
arrange them according to a standard Young tableau
of shape $\mu$, and place the remaining $\ell$ labels
in increasing order in the first row.
All column inequalities hold provided the $i$-th
smallest chosen label exceeds the $i$-th smallest
remaining label for every $i\in[1,r]$. By the ballot count, the number of such choices is
\[
 \binom{m}{r}-\binom{m}{r-1}
 =\frac{g+1}{g+r+1}\binom{m}{r}.
\]
Combining this with $\sum_{\mu\vdash r}(f^\mu)^2=r!$,
we obtain
\[
 b_r(m)\ge
 r!\left(\frac{g+1}{g+r+1}\binom{m}{r}\right)^2.
\]
Since
\[
 \frac{(m)_r^2}{(m)_{2r}}
 =\prod_{i=1}^r\left(1+\frac{r}{g+i}\right),
\]
it follows that
\[
 \frac{r!V_r}{(n)_d}
 \ge
 \frac{\prod_{i=2}^r(1+r/(g+i))}
      {1+r/(g+1)}
 >
 \frac{1+r(r-1)/(g+r)}{1+r/(g+1)}
 \ge1,
\]
where the last inequality follows from
$(r-2)g\ge1$.

\smallskip
\textup{(iii)}
Assume that $n\ge4d^2$ and
$1\le r\le\lfloor d/2\rfloor$.
Since $g+1\ge15d^2/4$, we have
\[
 1\le\frac{(m)_r^2}{(m)_{2r}}
 \le\exp\left(\frac{r^2}{g+1}\right)
 \le e^{1/15}.
\]
Moreover, $4r(2r+1)\le2d(d+1)\le g+1\le m$,
so $1-r(2r+1)/m\ge3/4$.
The desired bounds now follow from
Lemma~\ref{lem:b-bounds}.

\smallskip
\textup{(iv)}
For fixed $d$ and $r\ge1$,
Lemma~\ref{lem:b-bounds} gives
$b_r(m)=m^{2r}/r!+O_d(m^{2r-1})$.
Since $m=n-d+2r$ and
$V_r=(n)_{d-2r}b_r(m)$, we obtain
$V_r=n^d/r!+O_d(n^{d-1})$.
The case $r=0$ follows from $V_0=(n)_d$.
\end{proof}

We now bound the intersection of a lifted ball with any Ulam ball centered outside it. For $0\le r\le\lfloor d/2\rfloor$, we define
\[
 L_{d,r}\triangleq\frac{2r(r+1)+(d-r)(2d+1)}{r!}
 \le\frac{d(2d+1)}{r!}.
\]

\begin{lemma}\label{lem:external}
Let $1\le d<n$ and let $H=H(C,\pi,r)$ satisfy $|C|+2r=d$. If $\rho\in S_n\setminus H$, then
\[
 |H\cap B_d(\rho)|\le L_{d,r}n^{d-1}.
\]
\end{lemma}

\begin{proof}
Since $\rho\notin H$, we have $d_U(\rho-C,\pi)>r$. By Lemma~\ref{lem:witness}, there exists a subset $W\subseteq[n]\setminus C$ satisfying $|W|\le2r+2$ and $d_U(\rho|_W,\pi|_W)>r$. Set $m=n-|C|$. Every $\gamma\in H$ can be obtained by choosing an
$r$-subset $E$ of $[n]\setminus C$ and inserting the $d-r$ symbols
of $C\cup E$ into $\pi-E$. We count all such choices that yield
$\gamma\in B_d(\rho)$. 

\smallskip
\noindent\textit{Case 1. $E\cap W\ne\varnothing$.}
This case occurs only when $r\ge1$. Choose one symbol of $E$ from
$W$ and the other $r-1$ symbols from $[n]\setminus C$. For each choice of $E$, there are $(n)_{d-r}$ ways to assign positions to the symbols of $C\cup E$.
Thus this case contributes at most
\[
 |W|\binom{m-1}{r-1}(n)_{d-r}
 \le \frac{2r(r+1)}{r!}\,n^{d-1}.
\]

\smallskip
\noindent\textit{Case 2. $E\cap W=\varnothing$.}
Fix $E$ and suppose that the resulting permutation $\gamma$ lies in $B_d(\rho)$. Since $\gamma|_W=\pi|_W$ and $d_U(\gamma|_W,\rho|_W)>r$, any deletion set $U\subseteq[n]$ with $|U|\le d$ and $\gamma-U=\rho-U$ must contain at least $r+1$ symbols from $W$. Moreover, since $|C\cup E|=d-r$ and $W\cap(C\cup E)=\varnothing$, at least one symbol $x\in C\cup E$
does not belong to $U$. By Lemma~\ref{lem:position-shift}, the position of $x$ in $\gamma$
differs from its position in $\rho$ by at most $d$. For a fixed $E$, there are $d-r$ choices for $x$, at most
$2d+1$ choices for its position, and $(n-1)_{d-r-1}$ ways
to insert the remaining symbols of $C\cup E$.
Summing over all choices of $E$, this case contributes at most
\[
 \binom{m}{r}(d-r)(2d+1)(n-1)_{d-r-1}
 \le \frac{(d-r)(2d+1)}{r!}n^{d-1}.
\]
Combining the estimates from both cases completes the proof.
\end{proof}

\begin{corollary}\label{cor:maximal}
Let $1\le d<n$ and let $H=H(C,\pi,r)$ satisfy $|C|+2r=d$.
\begin{enumerate}
\item[\textup{(i)}] If $\mathcal{F}\subseteq H$ and $|\mathcal{F}|>L_{d,r}n^{d-1}$, then $H$ is the unique maximal anticode of diameter at most $d$ containing $\mathcal{F}$.
\item[\textup{(ii)}] For $r=0$, $H$ is always maximal. For $r\ge1$, $H$ is maximal if and only if $n\ge d+r+2$.
\item[\textup{(iii)}] If $H_1=H(C_1,\pi_1,r_1)$ and $H_2=H(C_2,\pi_2,r_2)$ are distinct maximal anticodes of diameter at most $d$ with $|C_i|+2r_i=d$, then
\[
 |H_1\cap H_2|\le\min\{L_{d,r_1},L_{d,r_2}\}n^{d-1}.
\]
\end{enumerate}
\end{corollary}

\begin{proof}
\textup{(i)} Suppose that an anticode of diameter at most $d$
contains $\mathcal{F}$ and some $\rho\notin H$.
Then $\mathcal{F}\subseteq H\cap B_d(\rho)$, contradicting
Lemma~\ref{lem:external}. Since $H$ has diameter at most $d$,
it is the unique maximal extension of $\mathcal{F}$.

\textup{(ii)} First, suppose that $n\ge d+r+2$, and let
$\rho\notin H$. By Lemma~\ref{lem:witness}, there exist
pairwise disjoint subsets $W_1,\ldots,W_k\subseteq[n]\setminus C$
such that $\rho$ and $\pi$ have opposite orders on each $W_i$ and $\sum_{i=1}^k(|W_i|-1)=r+1$. Let $W=\bigcup_{i=1}^k W_i$. Since $|W|\le2r+2$, at least
$n-d-2\ge r$ symbols lie outside $C\cup W$. We choose $r$ such symbols to form a set $E$.

Next, we insert $C\cup E$ into $\pi-E$ to construct
$\gamma\in H$ such that $\gamma|_{W_1\cup C\cup E}$ is the reversal
of $\rho|_{W_1\cup C\cup E}$. Since the prescribed order on
$W_1$ is exactly $\pi|_{W_1}$, the symbols assigned to each
gap of $\pi|_{W_1}$ can be inserted, in the prescribed order,
into a corresponding gap of $\pi-E$.
Consequently, $\gamma$ and $\rho$ have opposite
orders on each of $W_1\cup C\cup E,W_2,\ldots,W_k$.
Any common subsequence of $\gamma$ and $\rho$ contains at
most one symbol from each of these disjoint sets. Hence,
\[
 d_U(\gamma,\rho)\ge
 |C\cup E|+\sum_{i=1}^k(|W_i|-1)=d+1,
\]
which proves that $H$ is maximal.

If $n=d+1$, then $S_n$ has diameter $d$.
For $r=0$, we have $H=S_n$. For $r\ge1$, the reversal
of $\pi$ is at distance $2r>r$ from $\pi$, and hence
$H\subsetneq S_n$. Thus, when $n=d+1$, $H$ is maximal
if and only if $r=0$.

Finally, suppose that $d+2\le n\le d+r+1$.
Since $n-|C|\ge2r+2$, we can apply $r+1$ disjoint adjacent
transpositions to $\pi$ and then insert $C$ to obtain
a permutation $\rho$. Any common subsequence of $\rho-C$
and $\pi$ must omit at least one symbol from each transposed
pair, so $\rho\notin H$. On the other hand, for any $\gamma\in H$, choose an $r$-subset
$E\subseteq[n]\setminus C$ such that
$\gamma-(C\cup E)=\pi-E$. Since only $n-d-2\le r-1$
symbols of $\pi$ lie outside the transposed pairs,
$E$ meets at least one pair.
Thus, after deleting $C\cup E$ from both $\gamma$ and $\rho$,
their orders differ on at most $r$ transposed pairs.
Deleting one symbol from each of these pairs yields the
same sequence. Therefore,
\[
 d_U(\gamma,\rho)\le |C\cup E|+r=d.
\]
It follows that $H\cup\{\rho\}$ has diameter at most $d$,
and hence $H$ is not maximal.

\textup{(iii)} Without loss of generality, assume that
$L_{d,r_1}\le L_{d,r_2}$. If
$|H_1\cap H_2|>L_{d,r_1}n^{d-1}$, then by part~\textup{(i)},
$H_1$ is the unique maximal anticode of diameter at most $d$
containing $H_1\cap H_2$, contradicting the maximality of
$H_2$.
\end{proof}

\section{Decomposing two Ulam balls and the structural theorem}\label{sec:structure}

In this section, we decompose the intersection of two Ulam balls of radius $d$ whose centers lie at distance $d$ into a bounded number of lifted Ulam balls together with a small exceptional set. Building upon this decomposition, we prove Theorem~\ref{thm:structure}.

For integers $0\le j\le d$ and $0\le r\le\lfloor d/2\rfloor$, we define
\[
 w_j\triangleq\frac{1}{j!}\binom{d+j}{j}\binom{d}{j}\binom{2j}{j},
 \qquad
 I_d\triangleq 2\sum_{j=1}^d j^2w_j,
 \qquad
 M_r\triangleq\binom{d}{r}\binom{d-r}{r}\binom{2r}{r}.
\]

\begin{proposition}\label{prop:two-balls}
Let $\alpha,\beta\in S_n$ be such that $d_U(\alpha,\beta)=d\ge 1$. For each $0\le r\le\lfloor d/2\rfloor$, define
\[
 \mathcal{H}_r
 \triangleq
 \bigl\{H(C,\pi,r): |C|+2r=d,\ 
           \{\alpha,\beta\}\subseteq H(C,\pi,r)\bigr\}.
\]
Then $|\mathcal{H}_r|\le 2^d M_r$ for each such $r$. Moreover, there exists a set $\mathcal{E}\subseteq S_n$ with $|\mathcal{E}|\le 2^d I_d n^{d-1}$ such that
\[
 B_d(\alpha)\cap B_d(\beta)
 =
 \left(\bigcup_{r=0}^{\lfloor d/2\rfloor}
       \ \bigcup_{H\in\mathcal{H}_r} H\right)
 \sqcup \mathcal{E}.
\]
\end{proposition}

\begin{proof}
Let $\mathcal{E}$ consist of all permutations in $B_d(\alpha)\cap B_d(\beta)$ that lie outside every ball in the families $\mathcal{H}_r$. We divide the proof into three steps. In Step~1, we derive a restriction on the deletion sets for permutations in $\mathcal{E}$. In Step~2, we use this restriction to bound $|\mathcal{E}|$. In Step~3, we bound $|\mathcal{H}_r|$ and establish the decomposition.

\medskip
\noindent\emph{Step 1 (A restriction on deletion sets).}
For each $\gamma\in B_d(\alpha)\cap B_d(\beta)$, there exist subsets $A,B\subseteq[n]$ of size $d$ such that
\begin{equation}\label{eq:delete}
 \gamma-A=\alpha-A\qquad\text{and}\qquad
 \gamma-B=\beta-B.
\end{equation}
We call any such triple $(\gamma,A,B)$ a \emph{witness}.

Since $d_U(\alpha,\beta)=d$, Lemma~\ref{lem:candidates} yields a family of at most $2^d$ candidate sets of size $d$ for $\alpha$ and $\beta$. Given a witness $(\gamma,A,B)$ with $\gamma\in\mathcal{E}$, we have
\[
 \alpha-(A\cup B)=\gamma-(A\cup B)=\beta-(A\cup B).
\]
Thus $A\cup B$ contains at least one candidate set. Fix a candidate set $S\subseteq A\cup B$ and set $J=(A\cup B)\setminus S$. We show that $S$, $A\cap S$, and $B\cap S$ determine a subset $F\subseteq[n]\setminus S$ satisfying
\[
 J\cap F\ne\varnothing,\qquad |F|\le2|J|.
\]
We distinguish between two cases depending on whether $\alpha-S$ and $\beta-S$ agree.

\smallskip
\noindent\textit{Case 1. $\alpha-S\ne\beta-S$.}
Let $F$ be the lexicographically first pair of symbols whose relative orders in $\alpha-S$ and $\beta-S$ differ. Since the two sequences agree after deleting $J$, the set $J$ must contain at least one symbol of $F$. Hence $J\cap F\ne\varnothing$ and $|F|=2\le2|J|$.

\smallskip
\noindent\textit{Case 2. $\alpha-S=\beta-S$.}
Without loss of generality, we may assume that
$|S\setminus A|\le |S\setminus B|$, since otherwise we can interchange
$(\alpha,A)$ and $(\beta,B)$. Set
\[
 Q=S\setminus A,\qquad E=A\setminus S,\qquad r=|Q|=|E|.
\]
Since $S\setminus B\subseteq A\cap S$ and $|S\setminus B|\ge r$, we choose $P$ to be the lexicographically first $r$-subset of $S\setminus B$. Setting $C=(A\cap S)\setminus P$, we obtain
\[
 S=C\sqcup P\sqcup Q,\qquad
 A=C\sqcup P\sqcup E,\qquad |C|+2r=d.
\]

Observe that $\alpha-(C\cup P)$ and $\gamma-(C\cup E)$ have common symbol set $[n]\setminus A$ and agree on this set by $\alpha-A=\gamma-A$. Within each gap of this common subsequence, we insert the symbols of $E$ from that gap in $\alpha$ and the symbols of $P$ from that gap in $\gamma$. In doing so, we preserve the internal order within each set and place the symbols of $E$ before those of $P$. The resulting permutation $\pi\in S_{[n]\setminus C}$ satisfies
\[
 \pi-P=\alpha-(C\cup P),\qquad
 \pi-E=\gamma-(C\cup E).
\]
Furthermore, since $E\subseteq J$ and $B\subseteq C\cup Q\cup J$, we have
\[
 \begin{aligned}
  (\pi-Q)-P &= \alpha-S=\beta-S,\\
  (\pi-Q)-J &= \gamma-(C\cup Q\cup J)=\beta-(C\cup Q\cup J).
 \end{aligned}
\]
Consequently, $\pi-Q$ and $\beta-(C\cup Q)$ agree after deleting $P$ and also after deleting $J$.

If $\pi-Q=\beta-(C\cup Q)$, then the three $r$-subsets $P$, $Q$, and $E$ would place $\alpha$, $\beta$, and $\gamma$ in $H(C,\pi,r)$. Since $\gamma\in\mathcal{E}$, the sequences $\pi-Q$ and $\beta-(C\cup Q)$ must be distinct. They order the same symbols, so some adjacent pair in $\beta-(C\cup Q)$ appears in reversed order in $\pi-Q$. By the two deletion identities above, this pair has one symbol in $P$ and the other in $J$. The symbol lying in $J$ therefore belongs to
\[
 F=\bigl\{x\in[n]\setminus S :
          x\text{ is adjacent to a symbol of }P
          \text{ in }\beta-(C\cup Q)\bigr\},
\]
which implies that $J\cap F\ne\varnothing$ and $|F|\le2|P|=2r\le2|J|$. Note that the intersections $A\cap S$ and $B\cap S$, together with $S$ itself, uniquely determine whether $(\alpha,A)$ and $(\beta,B)$ are interchanged as well as the sets $P$, $Q$, and $C$. Hence they uniquely determine $F$ for the fixed centers $\alpha$ and $\beta$.

\medskip
\noindent\emph{Step 2 (Counting exceptional permutations).}
Fix a candidate set $S$ and an admissible size $j=|J|$. Since Step~1 guarantees $J\ne\varnothing$, we have
\[
 1\le j\le\min\{d,n-d\},\qquad
 |A\cup B|=d+j,\qquad |A\cap B|=d-j.
\]
List the symbols of $S$ followed by those of $J$, in increasing order within each block. The positions of $B\setminus A$ and $A\setminus B$ form an ordered pair of disjoint $j$-subsets of $[d+j]$. Their positions among the first $d$ entries determine $A\cap S$ and $B\cap S$, and therefore determine $F$. Since $|F|\le2j$, we can count the admissible sets $J$ by first choosing one symbol from $J\cap F$ and then choosing the remaining $j-1$ symbols. Once $J$ and the position pair are fixed, the pair $(A,B)$ is uniquely determined.

Next, for a fixed pair $(A,B)$, the relations in~\eqref{eq:delete} prescribe the relative orders of $\gamma$ on $B\setminus A$ and on $A\setminus B$, and also fix the relative order of every pair of symbols in $[n]\setminus(A\cap B)$ containing at least one symbol outside $A\cup B$. Consequently, $\gamma-(A\cap B)$ is completely determined by interleaving the two fixed orders on $B\setminus A$ and $A\setminus B$, which can be done in at most $\binom{2j}{j}$ ways. Assigning distinct positions in $[n]$ to the $d-j$ symbols of $A\cap B$ in $(n)_{d-j}$ ways then determines $\gamma$. Combining these factors, the number of exceptional permutations $\gamma$ associated with fixed $S$ and $j$ is at most
\[
 \underbrace{\binom{d+j}{j}\binom{d}{j}}_{\text{index pairs}}
 \underbrace{2j\binom{n-d-1}{j-1}}_{\text{choices of }J}
 \underbrace{\binom{2j}{j}(n)_{d-j}}_{\text{choices of }\gamma}
 \le2j^2w_jn^{d-1},
\]
where the inequality uses $\binom{n-d-1}{j-1}\le n^{j-1}/(j-1)!$ and $(n)_{d-j}\le n^{d-j}$. Since every $\gamma\in\mathcal{E}$ admits a witness and an associated candidate set, summing over $j\in[1,d]$ and the at most $2^d$ candidate sets gives
\[
 |\mathcal{E}|\le2^d\sum_{j=1}^d2j^2w_jn^{d-1}
 =2^dI_dn^{d-1}.
\]

\medskip
\noindent\emph{Step 3 (Counting covering lifted balls).}
For any lifted ball $H(C,\pi,r)\in\mathcal{H}_r$, since $\alpha,\beta\in H(C,\pi,r)$ and $n-|C|\ge r$, we can choose $P,Q\subseteq[n]\setminus C$ of size $r$ such that
\[
 \pi-P=\alpha-(C\cup P),\qquad
 \pi-Q=\beta-(C\cup Q).
\]
Setting $S=C\cup P\cup Q$, we have
\[
 \alpha-S=\pi-(P\cup Q)=\beta-S,\qquad
 d\le|S|\le|C|+2r=d.
\]
It follows that $|S|=d$ and $P\cap Q=\varnothing$. By Lemma~\ref{lem:candidates}, $S$ contains a candidate set of size $d$, which must be $S$ itself.

For each fixed candidate set $S$, there are $\binom{d}{r}\binom{d-r}{r}$ choices for the disjoint $r$-subsets $(P,Q)$. Each such choice determines $C=S\setminus(P\cup Q)$ as well as the restrictions $\pi-P$ and $\pi-Q$. By the same interleaving argument as in Step~2, these two restrictions can be merged to form $\pi$ in at most $\binom{2r}{r}$ ways. It follows that
\[
 |\mathcal{H}_r|
 \le2^d\binom{d}{r}\binom{d-r}{r}\binom{2r}{r}
 =2^dM_r.
\]
Finally, each ball in $\mathcal{H}_r$ contains $\alpha$ and $\beta$ and has diameter at most $d$, so it lies in $B_d(\alpha)\cap B_d(\beta)$. The disjoint decomposition follows directly from the definition of $\mathcal{E}$. This completes the proof.
\end{proof}

We now present an example to illustrate the construction in Step~1 of Proposition~\ref{prop:two-balls}.

\begin{example}
Let $n=5$, and take $\alpha=(1,3,2,4,5)$, $\beta=(3,1,4,2,5)$, and $\gamma=(5,3,1,2,4)$. Observe that $\alpha$ and $\beta$ agree after deleting $S=\{1,2\}$, giving $\alpha-S=\beta-S=(3,4,5)$. Their relative orders differ on the disjoint pairs $\{1,3\}$ and $\{2,4\}$, so any aligning deletion set must meet both pairs. Thus $d_U(\alpha,\beta)=2$ and $S$ is a candidate set. For $A=\{1,5\}$ and $B=\{2,5\}$, we have $\gamma-A=\alpha-A=(3,2,4)$ and $\gamma-B=\beta-B=(3,1,4)$. The construction in Step~1 gives $J=E=\{5\}$, $r=1$, $P=\{1\}$, $Q=\{2\}$, and $C=\varnothing$. In $\beta-(C\cup Q)=(3,1,4,5)$, the neighbors of $1$ are $3$ and $4$, so $F=\{3,4\}$ and $J\cap F=\varnothing$. Indeed, here $\gamma$ lies in a covering lifted ball rather than in $\mathcal{E}$. Specifically, the merged sequence $\pi=(3,1,2,4,5)$ satisfies
\[
 \begin{aligned}
  \pi-P&=\alpha-(C\cup P)=(3,2,4,5),\\
  \pi-E&=\gamma-(C\cup E)=(3,1,2,4),\\
  \pi-Q&=\beta-(C\cup Q)=(3,1,4,5),
 \end{aligned}
\]
which places $\alpha$, $\beta$, and $\gamma$ in $H(\varnothing,\pi,1)$.
\end{example}

Combining the bounds in Proposition~\ref{prop:two-balls} and Lemma~\ref{lem:external} leads to the threshold constant
\begin{equation}\label{eq:theta}
 \Theta_d \triangleq 2^d\left(I_d + \sum_{r=0}^{\lfloor d/2 \rfloor} M_r L_{d,r}\right).
\end{equation}
For fixed $j$ and $r$, the definitions of $w_j$ and $L_{d,r}$ and the identity $M_r=\binom{d}{2r}\binom{2r}{r}^2$ show that each quantity is nondecreasing in $d$ over its domain. Consequently, $\Theta_d$ is nondecreasing in $d$. Since $M_r\ge 1$ for every $0\le r\le\lfloor d/2\rfloor$, we have $\Theta_d\ge L_{d,r}$ for all such $r$. In particular, $\Theta_d\ge L_{d,0}=d(2d+1)\ge 1$. Moreover, $I_d\ge 2w_1=4d(d+1)$ implies $\Theta_d>4d^2$.

We are now ready to prove Theorem~\ref{thm:structure}.

\begin{proof}[Proof of Theorem~\ref{thm:structure}]
We first bound $\Theta_d$ above by $H_d$. Set $t=(4d(d+1))^{1/3}$. Pairing factors symmetrically gives
\[
 \binom{d+j}{j}\binom{d}{j}
 = \frac{1}{(j!)^2}\prod_{i=0}^{j-1}(d-i)(d+i+1)
 \le \frac{(d(d+1))^j}{(j!)^2}.
\]
By induction, we have $\binom{2j}{j}\le4^j/\sqrt{j+1}$. Setting $p_j=e^{-t}t^j/j!$, we obtain $w_j\le e^{3t}p_j^3/\sqrt{j+1}$. The maximum of $p_j$ is attained at $k=\lfloor t\rfloor\ge2$. Since $u^{2k+1}e^{-2u}$ is maximized at $u=k+1/2$, Stirling's inequality gives
\[
 t p_k^2
 \le \frac{(1+1/(2k))^{2k+1}}{2\pi e}
 <\frac{1+1/(2k)}{2\pi}\le\frac{5}{8\pi}<\frac{1}{5}.
\]
Meanwhile, the Cauchy--Schwarz inequality yields
\[
 \sum_{j\ge0}\frac{p_j}{\sqrt{j+1}}
 \le \sqrt{\sum_{j\ge0}\frac{p_j}{j+1}}
 =\sqrt{\frac{1-e^{-t}}{t}}<\frac{1}{\sqrt{t}}.
\]
Note that $p_j\le p_k$ for all $j\ge0$ and $j^2p_j^3=t^2p_{j-1}^2p_j$ for $j\ge1$. Combining these estimates gives
\[
 \sum_{j=0}^d w_j<\frac{e^{3t}}{5t^{3/2}},\qquad
 \sum_{j=1}^d j^2 w_j<\frac{t^2e^{3t}}{5t^{3/2}}.
\]
Since $M_r\le r!w_r$ and $L_{d,r}\le d(2d+1)/r!$, we deduce that
\[
 I_d + \sum_{r=0}^{\lfloor d/2 \rfloor} M_r L_{d,r}
 \le \frac{e^{3t}}{5t^{3/2}}\bigl(2t^2+d(2d+1)\bigr).
\]
Retaining $tp_k^2$ in place of $1/5$ in the preceding estimates and using $t^{3/2}=2\sqrt{d(d+1)}$, we obtain
\[
 \frac{\Theta_d}{H_d}
 <tp_k^2\left(x+\frac{2t^2}{x d(d+1)}\right),
 \qquad x=\sqrt{\frac{2d+1}{d+1}}.
\]
Since $t^2\le2d(d+1)$ and $1\le x\le\sqrt2$, the factor in parentheses is at most $x+4/x\le5$. Thus $\Theta_d<H_d$. For $d\ge4$, we have $k\ge4$, $t^2/[d(d+1)]<15/16$, and $5/4\le x\le3/2$. The factor in parentheses is then at most $x+15/(8x)\le11/4$, where the last inequality follows from $(x-5/4)(x-3/2)\le0$. Since $tp_k^2<9/(16\pi)$, we have $\Theta_d/H_d<99/(64\pi)<1/2$. Hence, for $d\ge4$,
\begin{equation}\label{eq:half-threshold}
 \Theta_d < \frac{H_d}{2}.
\end{equation}

Now assume that $|\mathcal{F}|>\Theta_d n^{d-1}$. We distinguish between two cases according to the diameter of $\mathcal{F}$.

\noindent\emph{Case 1.} The family $\mathcal{F}$ has diameter $d$. Choose $\alpha,\beta\in\mathcal{F}$ with $d_U(\alpha,\beta)=d$, so $\mathcal{F}\subseteq B_d(\alpha)\cap B_d(\beta)$. Suppose to the contrary that $\mathcal{F}$ is not contained in any lifted ball belonging to the covering families $\mathcal{H}_r$ of Proposition~\ref{prop:two-balls}. Then for every covering ball $H$, there exists some $\rho_H\in\mathcal{F}\setminus H$. Since $\mathcal{F}$ has diameter at most $d$, we have $\mathcal{F}\cap H\subseteq H\cap B_d(\rho_H)$, and hence Lemma~\ref{lem:external} implies $|\mathcal{F}\cap H|\le L_{d,r}n^{d-1}$ for every $H\in\mathcal{H}_r$. Combining this with the bounds on $|\mathcal{H}_r|$ and $|\mathcal{E}|$ from Proposition~\ref{prop:two-balls}, we obtain
\[
 |\mathcal{F}| \le 2^d I_d n^{d-1} + \sum_{r=0}^{\lfloor d/2 \rfloor} 2^d M_r L_{d,r} n^{d-1} = \Theta_d n^{d-1},
\]
which contradicts $|\mathcal{F}|>\Theta_d n^{d-1}$. Consequently, $\mathcal{F}\subseteq H(C,\pi,r)$ for some covering ball with $|C|+2r=d$. Since $|\mathcal{F}|>\Theta_d n^{d-1}\ge L_{d,r}n^{d-1}$, Corollary~\ref{cor:maximal}\textup{(i)} guarantees that $H(C,\pi,r)$ is the unique maximal extension of $\mathcal{F}$ of diameter at most $d$.

\noindent\emph{Case 2.} The family $\mathcal{F}$ has diameter $s<d$. Since $|\mathcal{F}|>\Theta_d n^{d-1}\ge n^{d-1}\ge1$, the family $\mathcal{F}$ contains at least two permutations, so $s\ge1$. By monotonicity, $|\mathcal{F}|>\Theta_s n^{s-1}$. Applying Case~1 with $s$ in place of $d$ yields a lifted ball $H(C,\pi,r)$ with $|C|+2r=s$ containing $\mathcal{F}$. Every member of this ball is obtained by choosing $r$ symbols outside $C$ and inserting them along with $C$ into the corresponding restriction of $\pi$. Thus $|\mathcal{F}|\le\binom{n-|C|}{r}(n)_{|C|+r}\le n^s\le n^{d-1}$, a contradiction. This completes the proof.
\end{proof}

\section{Exact extremal bounds and stability}\label{sec:extremal}
In this section, we combine Theorem~\ref{thm:structure} with the monotonicity of the lifted-ball sizes $V_r$ to derive Theorems~\ref{thm:max}, \ref{thm:nontriv}, and~\ref{thm:hierarchy}, as well as Corollary~\ref{cor:stability}.

\begin{lemma}\label{lem:level-comparison}
Let $1\le d<n$ and $0\le k\le\lfloor d/2\rfloor$ be such that $V_k>\Theta_d n^{d-1}$. Then the maximum size of an anticode $\mathcal{F}\subseteq S_n$ of diameter at most $d$ not contained in any lifted ball $H(C,\pi,r)$ with $|C|+2r=d$ and $r<k$ is $V_k$. Moreover, equality holds if and only if $\mathcal{F}=H(C,\pi,k)$ for some $C\subseteq[n]$ with $|C|=d-2k$ and $\pi\in S_{[n]\setminus C}$.
\end{lemma}

\begin{proof}
For any lifted ball $H=H(C,\pi,k)$ with $|C|=d-2k$, we have $|H|=V_k$, and its diameter is at most $d$. Since $V_k>\Theta_d n^{d-1}\ge L_{d,k}n^{d-1}$, Corollary~\ref{cor:maximal}\textup{(i)} implies that $H$ is maximal. Suppose that $H$ were contained in a lifted ball $H(C',\pi',r)$ with $|C'|+2r=d$ and $r<k$. Maximality would then imply $H=H(C',\pi',r)$, contradicting $V_k<V_r$ from Proposition~\ref{lem:volumes}\textup{(i)}. Thus $H$ satisfies the exclusion condition and attains size $V_k$.

Conversely, let $\mathcal{F}\subseteq S_n$ be any anticode satisfying the exclusion hypothesis with $|\mathcal{F}|\ge V_k$. Since $|\mathcal{F}|\ge V_k>\Theta_d n^{d-1}$, Theorem~\ref{thm:structure} implies that $\mathcal{F}\subseteq H(C,\pi,r)$ for some lifted ball with $|C|+2r=d$. By the exclusion hypothesis, we must have $r\ge k$. Proposition~\ref{lem:volumes}\textup{(i)} then yields
\[
 V_k \le |\mathcal{F}| \le |H(C,\pi,r)| = V_r \le V_k,
\]
which forces $r=k$ and $\mathcal{F}=H(C,\pi,k)$.
\end{proof}

For $1\le s\le n$, each pair of coordinates in $[s]$ takes equal values in $n^{s-1}$ sequences in $[n]^s$. Since $(n)_s$ counts the sequences in $[n]^s$ with distinct entries, the union bound gives
\begin{equation}\label{eq:falling}
 \frac{(n)_s}{n^{s-1}} \ge n - \binom{s}{2}.
\end{equation}

\begin{proof}[Proof of Theorem~\ref{thm:max}]
By~\eqref{eq:falling}, we have $V_0/n^{d-1}\ge n-\binom{d}{2}>\Theta_d$. A lifted ball of radius zero with $d$ free symbols is precisely a cylinder with $d$ free symbols. Hence the result follows from Lemma~\ref{lem:level-comparison} with $k=0$.
\end{proof}

\begin{proof}[Proof of Theorem~\ref{thm:nontriv}]
By~\eqref{eq:first-gap}, we have $V_0-V_1=(n)_{d-2}(n-d)\le n^{d-1}$. Combining this estimate with~\eqref{eq:falling} yields
\[
 \frac{V_1}{n^{d-1}} \ge n - \binom{d}{2} - 1 > \Theta_d.
\]
Setting $k=1$ in Lemma~\ref{lem:level-comparison}, the excluded lifted balls are those of radius zero, namely the cylinders with $d$ free symbols. The theorem follows.
\end{proof}

In the range of Theorem~\ref{thm:nontriv}, every anticode $\mathcal{F}\subseteq S_n$ of diameter at most $d$ with $(n)_d-|\mathcal{F}|<(n)_{d-2}(n-d)$ lies in a cylinder with $d$ free symbols. Meanwhile, any lifted ball of radius one with $d-2$ free symbols attains the deficit $(n)_{d-2}(n-d)$ and is not contained in any such cylinder.

\begin{proof}[Proof of Theorem~\ref{thm:hierarchy}]
By Proposition~\ref{lem:volumes}\textup{(ii)} and~\eqref{eq:falling}, we have
\[
 V_k>\frac{(n)_d}{k!}\ge
 \frac{n-\binom{d}{2}}{k!}n^{d-1}\ge\Theta_d n^{d-1}.
\]
The first inequality is strict, so Lemma~\ref{lem:level-comparison} applies even when $n=k!\Theta_d+\binom{d}{2}$. Moreover, if $|\mathcal{F}|>V_k$, then Theorem~\ref{thm:structure} yields a unique maximal extension. Since $V_r\le V_k$ for all $r\ge k$, this extension has radius smaller than $k$.
\end{proof}

\begin{proof}[Proof of Corollary~\ref{cor:stability}]
\textup{(i)}
Let $\mathcal{F}$ be a lifted ball of radius one with $d-2$ free symbols.
By~\eqref{eq:first-gap}, we have $|\mathcal{F}|=V_1=(1-o(1))V_0$.
By Theorem~\ref{thm:max}, every maximum anticode $\mathcal{G}$ is a cylinder with $d$ free symbols.
Since $V_1<V_0$ and $\mathcal{F}$ is maximal for sufficiently large $n$ by Corollary~\ref{cor:maximal}\textup{(ii)}, Corollary~\ref{cor:maximal}\textup{(iii)} gives $|\mathcal{F}\cap\mathcal{G}|=O(n^{d-1})$.

\smallskip
\textup{(ii)}
Since $|\mathcal{F}|>(1/2+\varepsilon)V_0>\Theta_d n^{d-1}$ for sufficiently large $n$, Theorem~\ref{thm:structure} gives a unique maximal extension $H=H(C,\pi,r)$ with $|C|+2r=d$.
If $r\ge2$, then Proposition~\ref{lem:volumes}\textup{(i)} and~\textup{(iv)} give
\[
 |\mathcal{F}|\le V_r\le V_2
 =\left(\frac12+o(1)\right)V_0,
\]
a contradiction for sufficiently large $n$.
Hence $r\in\{0,1\}$.

To establish sharpness, let $\mathcal{F}$ be a lifted ball of radius two with $d-4$ free symbols, where $d\ge4$.
By Proposition~\ref{lem:volumes}\textup{(ii)}, we have $|\mathcal{F}|=V_2>V_0/2$.
Since $\mathcal{F}$ is maximal for sufficiently large $n$ by Corollary~\ref{cor:maximal}\textup{(ii)} and $V_2<V_1<V_0$, it is not contained in any lifted ball of radius zero or one with $|C|+2r=d$.
Thus the constant $1/2$ is best possible.
\end{proof}

\section{Concluding remarks}\label{sec:remarks}
In this paper, we characterized the structure of large anticodes in $S_n$ in terms of lifted Ulam balls. Combining this characterization with the strict monotonicity of the lifted-ball sizes, we resolved the Ulam diametric conjecture of Devlin and Douhovnikoff for all $n>\Theta_d+\binom{d}{2}$ and obtained a hierarchy of exact extremal bounds. 

In contrast to the usual stability phenomenon in extremal combinatorics, our results also reveal that anticodes of nearly maximum size need not be structurally close to any maximum anticode. For fixed $d\ge2$, cylinders ($r=0$) and lifted balls of radius one ($r=1$) with $|C|+2r=d$ both have leading term $n^d$, and their sizes differ by $(n)_{d-2}(n-d)$. 
For sufficiently large $n$, any two distinct balls of these types are maximal and intersect in at most $O_d(n^{d-1})$ permutations by Corollary~\ref{cor:maximal}.

The lower bounds imposed on $n$ in Theorems~\ref{thm:max} and~\ref{thm:nontriv} are chosen to ensure that $V_0$ and $V_1$, respectively, exceed the structural threshold $\Theta_d n^{d-1}$. More generally, at level $k$ in Theorem~\ref{thm:hierarchy}, the lower bound on $n$ guarantees that $V_k$ (and hence, by monotonicity, every $V_r$ with $r\le k$) exceeds $\Theta_d n^{d-1}$. Note that $V_0$ is conjectured to remain optimal for all $0\le d\le n$. In contrast, the nontrivial bound $V_1$ can fail for small values of $n$, as shown by the following example.

\begin{example}
For $(n,d)=(5,2)$, let $\mathcal{F}$ be the family of permutations of $\{a,b,c,x,y\}$ in which $x$ precedes $y$ and at least two of $a,b,c$ precede $x$. There are $6$ permutations with all three symbols before $x$, and $\binom{3}{2}\cdot 2!\cdot 2=12$ permutations with exactly two symbols before $x$. Thus $|\mathcal{F}|=18$. For any two members of $\mathcal{F}$, their subsets of $\{a,b,c\}$ preceding $x$ share at least one symbol $z$. The two members therefore share the subsequence $zxy$ and have Ulam distance at most $2$. Moreover, the members $(a,b,x,y,c)$ and $(c,a,x,y,b)$ have opposite orders on the disjoint pairs $\{b,x\}$ and $\{c,y\}$. At least one symbol from each pair must be deleted to align them, so $\mathcal{F}$ has diameter $2$.

On the other hand, among the permutations in $\mathcal{F}$ with all of $a,b,c$ before $x$, each pair from $\{a,b,c\}$ appears in both relative orders. For each $z\in\{a,b,c\}$, some member places $z$ before $x$ and another places $z$ after $y$. Consequently, $\{x,y\}$ is the only pair whose relative order is fixed across $\mathcal{F}$. It follows that $\mathcal{F}$ has no common subsequence of length $3$ and is therefore nontrivial. Nevertheless, its size $18$ exceeds $V_1=17$.
\end{example}

We list two open problems arising from this work.
\begin{itemize}
\item For $1\le d<n$, Theorem~\ref{thm:structure} gives the upper bound $\Theta_d n^{d-1}$ on the size of an anticode of diameter at most $d$ not contained in any lifted ball with $|C|+2r=d$. It remains an open problem to determine the exact maximum size and characterize the extremal families whenever such anticodes exist.
\item In Theorem~\ref{thm:max}, the conjecture of Devlin and Douhovnikoff is proved for $n>\Theta_d+\binom{d}{2}$, where $\Theta_d=2^{d+O(d^{2/3})}$. It would be of interest to lower this threshold on $n$, and ultimately to settle the conjecture for all $0\le d\le n$.
\end{itemize}

\section*{Funding}
This work was supported in part by the National Key Research and Development
Program of China under Grant 2025YFC3409900, in part by the National Natural
Science Foundation of China under Grant 12231014, in part by Beijing Scholars
Program, in part by the Postdoctoral Fellowship Program and China Postdoctoral
Science Foundation under Grant Number BX2026006, and in part by the China
Postdoctoral Science Foundation under Grant 2026M802863.

\end{document}